\documentclass[12pt,oneside]{article}
\usepackage{amsfonts,latexsym}
\usepackage{amsmath}
\usepackage{amsthm}
\usepackage{amssymb}
\usepackage{color}

\usepackage{indentfirst,amsmath,amssymb}

\usepackage{bm}
\usepackage{amsthm}
\usepackage{latexsym}
\usepackage[hypertexnames=false]{hyperref}
\hypersetup{
    CJKbookmarks=true,
    colorlinks=true,
    linkcolor=blue,
    citecolor=blue,
    urlcolor=blue
}
\usepackage[numbers,sort&compress]{natbib}
\newtheorem{theorem}{\indent Theorem\!}[section]
\newtheorem{proposition}[theorem]{\indent Proposition\!}

\newtheorem{lemma}[theorem]{\indent Lemma\!}
\newtheorem{remark}[theorem]{\indent Remark\!}
\newtheorem{corollary}[theorem]{\indent Corollary\!}

\numberwithin{equation}{section}
\allowdisplaybreaks[3]  

\newcommand{\R}{\mathbb R}
\newcommand{\dd}{\,\mathrm d}
\newcommand{\id}{\mathrm{id}}

\begin{document}

\title{
Sharp stability for the Pr\'ekopa-Leindler inequality in terms of moment measures
}
\author{\normalsize  Denghui Wu\thanks{Corresponding author.}, Zhiyuan Du, Xiangjun Zhao}

\begin{NoHyper}
\end{NoHyper}

\date{}
\maketitle

\renewcommand{\baselinestretch}{1.0}

\begin{abstract}
This paper studies the stability of the Pr\'ekopa-Leindler inequality via moment measures. Let $f=e^{-u}$ and $g=e^{-v}$ be log-concave probability densities on $\mathbb R^n$. If $u,v\in C^2(\mathbb R^n)$ with $\nabla^2u,\nabla^2v\preceq K{\rm Id}_n$ for some $K>0$, and $0<\lambda<1$, then
\[\delta_\lambda(f,g)\ge\frac{\lambda(1-\lambda)}{2K}W_2^2(\mu_u,\mu_v),\]
where $\delta_\lambda(f,g)$ is the logarithmic deficit of the Pr\'ekopa-Leindler inequality, and $W_2^2(\mu_u,\mu_v)$ is the squared Wasserstein distance between the moment measures $\mu_u$ and $\mu_v$. We also characterize the equality condition and prove the sharpness of  the stability constant $\frac{\lambda(1-\lambda)}{2K}$, even under the two-sided Hessian bounds $k{\rm Id}_n\preceq\nabla^2u,\nabla^2v\preceq K{\rm Id}_n$ for given $0<k<K$.

\vskip2mm
\end{abstract}

\setcounter{equation}{0}

\section{Introduction}\label{sec:1}
For $0<\lambda<1$, the Pr\'ekopa-Leindler inequality \cite{Prekopa,Leindler,BL}
states that if $f,g,h$ are nonnegative integrable functions on $\R^n$
satisfying
\begin{equation}\label{eq1.1}
h((1-\lambda)x+\lambda y)
\ge f(x)^{1-\lambda}g(y)^\lambda, ~~x,y\in\R^n,
\end{equation}
then
$\int_{\R^n}h\geq (\int_{\R^n}f)^{1-\lambda}(\int_{\R^n}g)^\lambda$,
with equality if and only if there exist
$a=\frac{\int_{\R^n}g}{\int_{\R^n}f}>0$, $w\in\R^n$, and a log-concave function $\widetilde h$
such that $h=\widetilde h$,
$f=a^{-\lambda}\widetilde h(\cdot-\lambda w)$, and
$g=a^{1-\lambda}\widetilde h(\cdot+(1-\lambda)w)$
almost everywhere.
This inequality is a functional form of the famous
Brunn-Minkowski inequality (see, e.g., \cite{Gardner02,Schneider14}).
These inequalities have been generalized to many different spaces and used to solve various problems in convex geometry (see, e.g., \cite{Gardner02,HLPRY25-1,LZ26,LYZ02,Schneider14,WQB26,WX20,WYW26,XZ21}).

A natural stability question is whether one can expect
the functions $f,g,h$ to be close to the same log-concave function after multiplication and translations when the deficit in the Pr\'ekopa-Leindler inequality is close to zero.
If $f,g$ are log-concave probability densities on $\R^n$,
for the smallest function $h$ satisfying \eqref{eq1.1},
the Pr\'ekopa-Leindler inequality gives $\int_{\R^n}h\geq 1$ with equality
if and only if $f,g$ are equal up to a translation.
Then the stability problem is to estimate their distances to
the same log-concave probability density after translations when
$$\int_{\R^n}h\le1+\varepsilon,\text{ with }\varepsilon>0.$$
Ball and B\"or\"oczky \cite{BB} established a stability estimate
when $f,g$ are one-dimensional log-concave functions,
which has been improved to a sharp estimate by Figalli and Ramos \cite{FR}.
For multiple log-concave input functions, the sharp stability has been proved
by the authors \cite{WDZ}.
Without the log-concave assumptions, Figalli, van Hintum, and Tiba \cite{FHT}
recently established sharp stability for the Pr\'ekopa-Leindler and Borell-Brascamp-Lieb inequalities. See \cite{FJ2017,FMP2010,FMP2008,FvHT2023,Groemer1988,Groemer1993} for more stability estimates of the Brunn-Minkowski and Pr\'ekopa-Leindler inequalities.

For log-concave probability cases, equality in the Pr\'ekopa-Leindler inequality holds only
when $f,g$ are equal up to a translation.
This motivates us to study the stability of the Pr\'ekopa-Leindler inequality
by using the moment measure, which remains unchanged under translating $u(\cdot)$ to $u(\cdot-x_0)$, with $x_0\in\mathbb R^n$ (see e.g. \cite{CEK}).
Let us recall the definition.
For a convex function $u:\mathbb R^n\to \mathbb R\cup \{+\infty\}$
with $0<\int_{\mathbb R^n} e^{-u(x)}dx<\infty$, its
moment measure $\mu_u$ is a Borel measure on $\mathbb R^n$
which is the push-forward of $e^{-u(x)}dx$ under $\nabla u$.

One advantage of applying the moment measures is that
they allow us to estimate the deficit in terms of the Wasserstein
distance between the moment measures of $u=-\log f$ and $v=-\log g$,
without translating the potentials, since the moment measures
are unchanged under such translations.
Note that moment measures have been recently used in
the other stability problems by Machado and Ramos \cite{MR} and Bonnet and Rubinstein \cite{BR} by using $L^1$ estimates for densities modulo translations.
In this work, we establish a sharp lower bound for the Pr\'ekopa-Leindler deficit
in terms of the squared Wasserstein distance between their moment measures.

For $K>0$ and an integer
$n\ge1$, we define
\[
\mathcal P_K=
\left\{e^{-u}:u\in C^2(\R^n),\quad
0\preceq\nabla^2u\preceq K{\rm Id}_n,\quad
\int_{\R^n}e^{-u(x)}dx=1\right\}.
\]
Here $\nabla^2u$ is the Hessian matrix of $u$, and ${\rm Id}_n$ is
the identity matrix. For symmetric matrices $A,B$, the notation
$A\preceq B$ means that $B-A$ is positive semidefinite.
The Hessian bounds mean that $u$ is convex and $\nabla u$ is
$K$-Lipschitz.

Throughout, $0<\lambda<1$, and $|\cdot|$ and
$\langle\cdot,\cdot\rangle$ denote the Euclidean norm and
inner product in $\mathbb R^n$.
For $f=e^{-u},g=e^{-v}\in\mathcal P_K$, the moment measures
of $u,v$ are
\[
\mu_u=(\nabla u)_\#(f\dd x),\qquad
\mu_v=(\nabla v)_\#(g\dd x),
\]
where $\#$ denotes push-forward.
We show in Lemma~\ref{lem:2.1}
that $\mu_u,\mu_v$ have mean zero and finite second moments.
The squared Wasserstein distance between $\mu_u$ and $\mu_v$ is defined by
\[
W_2^2(\mu_u,\mu_v)=\inf_{\pi\in\Pi(\mu_u,\mu_v)}
\int_{\R^n\times\R^n}|\xi-\zeta|^2\dd\pi(\xi,\zeta),
\]
where $\Pi(\mu_u,\mu_v)$ is the set of probability measures
with first marginal $\mu_u$ and second marginal $\mu_v$.
It is shown in \cite[Proposition~1 and Theorem~2]{CEK}
that $W_2(\mu_u,\mu_v)=0$ if and only if $f,g$ are translates
of each other.

For log-concave functions $f=e^{-u},g=e^{-v}\in \mathcal P_K$, we define
\begin{equation}\label{eq1.2}
w_\lambda(z)=\inf_{(1-\lambda)x+\lambda y=z}
\{(1-\lambda)u(x)+\lambda v(y)\}.
\end{equation}
Remark that $w_\lambda$ is finite and convex, and
$0<\int_{\R^n}e^{-w_\lambda}<\infty$ (see, e.g., \cite[Lemma 7.3]{BD2021}).
For $f,g\in\mathcal P_K$, the logarithmic deficit of the Pr\'ekopa-Leindler inequality
is defined by
\[\delta_\lambda(f,g)=\log\int_{\R^n}e^{-w_\lambda(z)}\dd z.\]
For every integrable $h$
satisfying \eqref{eq1.1}, we have
$0\le\delta_\lambda(f,g)\le\log\int_{\R^n}h, $
since $e^{-w_\lambda}$ is the smallest function
satisfying \eqref{eq1.1} for $f,g$.

Our first main result gives an upper bound of
the Wasserstein distance between $\mu_u,\mu_v$ in terms of $\delta_\lambda(f,g)$.

\begin{theorem}\label{thm:1.1}
For every $n\ge1$, $K>0$, $0<\lambda<1$, and
$f=e^{-u},g=e^{-v}\in\mathcal P_K$,
\begin{equation}\label{eq1.3}
\delta_\lambda(f,g)\ge
\frac{\lambda(1-\lambda)}{2K}W_2^2(\mu_u,\mu_v),
\end{equation}
with equality if and only if $g(y)=f(y-c)$ for some $c\in\R^n$.
\end{theorem}

In the above theorem, the stability constant is dependent on
the upper Hessian bound $K$ for the potentials of $f,g\in\mathcal P_K$,
and is independent of $n$.
The dependence on $K$ agrees with the scale transform. Indeed,
the dilations $f_a(x)=a^{-n}f(x/a)$ and $g_a(x)=a^{-n}g(x/a), ~a>0$,
leave the deficit unchanged, while the upper Hessian bound
and the squared Wasserstein distance between $\mu_u,\mu_v$ are divided by $a^2$.

Under the assumptions of Theorem~\ref{thm:1.1},
if $h$ satisfies \eqref{eq1.1} and
$\int_{\R^n}h\le1+\varepsilon$ with $\varepsilon>0$, then
\[
W_2(\mu_u,\mu_v)\le\left(\frac{2K\log(1+\varepsilon)}{\lambda(1-\lambda)}\right)^{1/2}
\leq \left(\frac{2K\varepsilon}{\lambda(1-\lambda)}\right)^{1/2}.
\]
We note that in the equality case, log-concave functions $f,g$ are equal up to a translation,
which gives $\delta_\lambda(f,g)=0$ and $\mu_u=\mu_v$.

In Theorem \ref{thm:3.3}, we establish a stronger estimate
of Theorem \ref{thm:1.1} by using Knothe's transport map.
That estimate includes the cost of a coupling of $\mu_u,\mu_v$
and two additional nonnegative terms: a Jacobian term and
a squared gradient  remainder.
The remainder is the difference between the weighted average
of the gradients of $u,v$ and the gradient of $w_\lambda$.

We next prove that the coefficient in \eqref{eq1.3}
is optimal, even under a given positive lower Hessian bound.
For $0\le k <K$, let $\mathcal P_{k,K}$
consist of the densities $e^{-u}\in\mathcal P_K$
satisfying $\nabla^2u\succeq k {\rm Id}_n$.

\begin{theorem}\label{thm:1.2}
Fix $n\ge1$, $0\le k <K$, and $0<\lambda<1$. Then
\begin{equation}\label{eq1.4}
\inf_{\substack{f=e^{-u},\,g=e^{-v}\in\mathcal P_{k,K}\\W_2(\mu_u,\mu_v)>0}}
\frac{\delta_\lambda(f,g)}{W_2^2(\mu_u,\mu_v)}
=\frac{\lambda(1-\lambda)}{2K}.
\end{equation}
\end{theorem}

This gives the sharpness of the stability constant,
although the explicit infimum in \eqref{eq1.4} is not attained.
The proof of Theorem~\ref{thm:1.2} uses small
perturbations of a Gaussian density that satisfy the given
lower and upper Hessian bounds.
The perturbation argument also shows that the stability constant $\frac{\lambda(1-\lambda)}{2K}$
remains optimal after removing two additional terms from $\delta_\lambda(f,g)$ in Remark \ref{rem:4.3}.

Note that Theorem~\ref{thm:1.1} can also be extended to positive integrable
functions $\widetilde f,\widetilde g$ with the same regularity and Hessian bounds.
The right-hand side uses the moment measures of the potentials
of $\frac{\widetilde f}{\int\widetilde f}$ and
$\frac{\widetilde g}{\int\widetilde g}$.
For every integrable $\widetilde h$ satisfying
\eqref{eq1.1} with $\widetilde f,\widetilde g$,
the left-hand side can be replaced by
\[
\log\frac{\int_{\R^n}\widetilde h}
{
\left(\int_{\R^n}\widetilde f\right)^{1-\lambda}
\left(\int_{\R^n}\widetilde g\right)^\lambda}.
\]
Normalization adds constants to the potentials, and their
gradients and Hessians are unchanged.

Section~\ref{sec:2} gives some integral estimates.
Section~\ref{sec:3} proves Theorem \ref{thm:1.1} about the stability estimates and
characterizes equality. Corollary \ref{cor:3.4} extends Theorem \ref{thm:1.1} to
general matrix upper bounds on the Hessians.
Section~\ref{sec:4} proves the optimality statements
using Gaussian perturbations.

\section{Preliminaries}\label{sec:2}

Let $f:\R^n\to[0,\infty)$ be a log-concave function
which is not almost everywhere zero.
Then $\int_{\R^n}f\dd x<\infty$ if and only if there exist
constants $A,B>0$ such that $f(x)\le Ae^{-B|x|}$
for all $x\in\R^n$; see \cite[Lemma~2.1]{Klartag08}.
The following lemma gives gradient estimates for $f=e^{-u}\in\mathcal P_K$,
using the upper bound on the Hessian of $u$.

\begin{lemma}\label{lem:2.1}
Let $f=e^{-u}\in\mathcal P_K$.
There are constants $b>0$ and $C<\infty$, depending on $u$, such that
\[
f(x)\le Ce^{-b|x|},\qquad
|\nabla f(x)|\le C(1+|x|)e^{-b|x|}.
\]
Moreover,
\begin{equation}\label{eq2.1}
\int_{\R^n}|x|^2f\dd x<\infty,\quad
\int_{\R^n}\nabla u f\dd x=0,\quad
\int_{\R^n}|\nabla u|^2f\dd x=\int_{\R^n}\Delta u f\dd x\le nK.
\end{equation}
In particular, $\mu_u$ has mean zero and a finite second moment.
\end{lemma}

\begin{proof}
Since $f$ is log-concave and $\int_{\R^n}f\dd x=1$,
the tail estimate $f(x)\le Ce^{-b|x|}$ holds
for some constants $b>0$ and $C<\infty$
(see, e.g., \cite[Lemma~2.1]{Klartag08}).

We next estimate the derivatives. The Hessian of $u$ is symmetric
with eigenvalues in $[0,K]$. Therefore, $|\nabla^2u(tx)x|\le K|x|$
for $x\in\mathbb R^n$ and $t\in[0,1]$.
It follows from the fundamental theorem of calculus that
\[
\nabla u(x)-\nabla u(0)=\int_0^1\nabla^2u(tx)x\dd t,
\qquad
|\nabla u(x)|\le|\nabla u(0)|+K|x|.
\]
Therefore, it holds
\[
|\nabla f(x)|=f(x)|\nabla u(x)|
\le C_1(1+|x|)e^{-b|x|},
\]
for some constant $C_1>0$.
Moreover, we have
\[
\int_{\R^n}\bigl(|x|^2+|\nabla u(x)|^2\bigr)f(x)\dd x
\le C_2\int_{\R^n}(1+|x|^2)e^{-b|x|}\dd x<\infty.
\]

It remains to prove the identities in \eqref{eq2.1}.
For each coordinate $i$, it holds
\[
\partial_i f=-(\partial_i u)f,\qquad
\partial_{ii}f=\bigl((\partial_i u)^2-\partial_{ii} u\bigr)f.
\]
Since $0\le\partial_{ii} u\le K$, the estimates above give
\[
|\partial_i f(x)|+|\partial_{ii}f(x)|
\leq C(1+|x|^2)e^{-b|x|},\text{ for every } x\in\mathbb R^n.
\]
Thus, both derivatives are absolutely integrable on $\R^n$.
For fixed  $x_j$-coordinates with $j\neq i$, $f$ and $\partial_i f$ tend to
zero at both ends of the $x_i$-axis.
By the integration by parts, we have, for every $i$,
\[
\int_{\R^n}(\partial_i u)f\dd x=0,
\qquad
\int_{\R^n}(\partial_i u)^2f\dd x
=\int_{\R^n}(\partial_{ii} u)f\dd x.
\]
The third part of \eqref{eq2.1} follows from
summing the second  identity above over $i$, and using $\Delta u\le nK$ and $\int f=1$.

Finally, the push-forward definition gives
\[
\int_{\R^n}\xi\dd\mu_u(\xi)=\int_{\R^n}\nabla u f\dd x=0,
\qquad
\int_{\R^n}|\xi|^2\dd\mu_u(\xi)
=\int_{\R^n}|\nabla u|^2f\dd x\le nK.
\]
Thus $\mu_u$ has mean zero and a finite second moment.
\end{proof}

The next lemma gives an upper bound for $W_2^2(\mu_u,\mu_v)$ for $f,g\in\mathcal P_K$
by using Knothe's map.

\begin{lemma}\label{lem:2.2}
For $f,g\in\mathcal P_K$,
\[
W_2^2(\mu_u,\mu_v)\leq \int_{\R^n}|\nabla u(x)-\nabla v(T(x))|^2f(x)\dd x\leq4nK.
\]
\end{lemma}

\begin{proof}
Let $f^{(i)}$ be the marginal density of $f$ on the first $i$ coordinates,
for $i=1,\cdots,n-1$, and let $f^{(0)}=1$ and $f^{(n)}=f$.
For $i=1,\cdots,n$, we define the conditional density as
\begin{align*}
f_i(t\mid x_1,\cdots,x_{i-1})
&=\frac{f^{(i)}(x_1,\cdots,x_{i-1},t)}{f^{(i-1)}(x_1,\cdots,x_{i-1})}.
\end{align*}
Let $g^{(i)},g_i$ be the corresponding functions for $g$.
It follows from Lemma~\ref{lem:2.1} that all marginal densities
$f^{(i)},g^{(i)}$ are finite and positive.
For every $i$, we define $T_i$ by
\begin{equation}\label{eq2.2}
\int_{-\infty}^{T_i(x)} g_i(s\mid T_1(x),\cdots,T_{i-1}(x))\dd s
=\int_{-\infty}^{x_i} f_i(s\mid x_1,\cdots,x_{i-1})\dd s,\text{ for } x_i\in\mathbb R.
\end{equation}
Note that $f_i,g_i$ are positive and $\int f_i dt=\int g_idt=1$.
Then $T_i$ is well-defined, since $T_i(x)$ is uniquely determined
for every $x\in\R^n$.
The map $T=(T_1,\cdots,T_n):\R^n\to\R^n$ is triangular,
since $T_i$ depends only on $x_1,\cdots,x_i$.

Let us show $T\in C^1$. From Lemma~\ref{lem:2.1}, we have
\begin{align*}
f(x)+g(x)+|\nabla f(x)|+|\nabla g(x)|
\leq C_1(1+|x|)e^{-b_1|x|}
\leq C_2e^{-b_2\frac{|x|}{2}}\leq C\prod_{j=1}^n e^{-\frac{b|x_j|}{2\sqrt n}},
\end{align*}
where we used $\sum_j|x_j|\le\sqrt n|x|$.
This bound implies the continuity of the marginal densities
by the dominated convergence theorem,
and then the continuity of the conditional densities.
Since $f,g$ are positive and $C^1$, the above bound,
together with \cite[Lemma~2.6]{BKM}, shows $T\in C^1$.

Since $T_1,\cdots,T_{i-1}$ do not depend on $x_i$,
differentiating \eqref{eq2.2} with respect to $x_i$ gives
\[
\partial_iT_i(x)
=\frac{f_i(x_i\mid x_1,\cdots,x_{i-1})}
{g_i(T_i(x)\mid T_1(x),\cdots,T_{i-1}(x))}>0,\quad i=1,\cdots,n.
\]
Multiplying these identities over $i$ and using the definitions
of the conditional densities, it shows
$T:\R^n\to\R^n$ is $C^1$ diffeomorphism such that $\partial_iT_i>0$ and
\begin{equation}\label{eq2.3}
f(x)=g(T(x))\prod_{i=1}^n \partial_iT_i(x).
\end{equation}

Since $\partial_iT_i>0$ for each $i$, the map $x_i\mapsto T_i(x)$
is strictly increasing and $T_i(x)\to\pm\infty$ as $x_i\to\pm\infty$
by using \eqref{eq2.2}.
Then the map $$(S_\lambda)_i(x)=(1-\lambda)x_i+\lambda T_i(x)$$
also has these properties.
Moreover, both maps are $C^1$ and triangular  bijections.
Hence,
\[
\det DS_\lambda =\prod_{i=1}^n(1-\lambda+\lambda\partial_iT_i)>0.
\]
Since also $\det DT=\prod_{i=1}^n\partial_iT_i>0$,
the inverse function theorem gives $C^1$ inverses.
By \eqref{eq2.3} and change of variables,
we have $T_\#(f\dd x)=g\dd y$.

Since $T_\#(f\dd x)=g\dd y$, the measure
$(\nabla u,\nabla v\circ T)_\#(f\dd x)$ is a coupling
of $\mu_u,\mu_v$.
Using this coupling in the definition of $W_2$,
$|a-b|^2\le2|a|^2+2|b|^2$ and then \eqref{eq2.1}, we obtain
\begin{align*}
W_2^2(\mu_u,\mu_v)
&\le\int_{\R^n}|\nabla u(x)-\nabla v(T(x))|^2f(x)\dd x\\
&\le2\int_{\R^n}|\nabla u|^2f\dd x
+2\int_{\R^n}|\nabla v|^2g\dd x
\leq 4nK.
\end{align*}
\end{proof}

We remark that the map $T:\R^n\to\R^n$ in the proof is
$C^1$ diffeomorphism such that $\partial_iT_i>0$ and
$f(x)=g(T(x))\prod_{i=1}^n \partial_iT_i(x).$
Therefore, the map $(S_\lambda)_i(x)=(1-\lambda)x_i+\lambda T_i(x)$
also has these properties.

\section{Proof of Theorem \ref{thm:1.1}}\label{sec:3}

The next lemma gives a pointwise lower bound in terms of gradients,
which will be used, together with the transport map, to estimate the stability.

\begin{lemma}\label{lem:3.1}
For $f=e^{-u},g=e^{-v}\in\mathcal P_K$, the infimum in \eqref{eq1.2}
is attained for every $z\in\R^n$, and
$w_\lambda\in C^1(\R^n)$.
For any $x,y\in\R^n$, and $z=(1-\lambda)x+\lambda y$, we have
\begin{equation}\label{eq3.1}
\begin{aligned}
(1-\lambda)u(x)+\lambda v(y)-w_\lambda(z)
&\ge \frac{\lambda(1-\lambda)}{2K}
\lvert\nabla u(x)-\nabla v(y)\rvert^2\\
&\quad+\frac1{2K}
\bigl\lvert(1-\lambda)\nabla u(x)+\lambda\nabla v(y)
-\nabla w_\lambda(z)\bigr\rvert^2.
\end{aligned}
\end{equation}
\end{lemma}

\begin{proof}
Let $z\in\R^n$ be fixed. Lemma~\ref{lem:2.1} gives constants
$b>0$ and $C$ such that
$u(x)\ge b|x|-C$ and $v(y)\ge b|y|-C$.
For every $x,y$ with $(1-\lambda)x+\lambda y=z$,
the triangle inequality gives
$(1-\lambda)u(x)+\lambda v(y)\geq b\Big((1-\lambda)|x|+\lambda |y|\Big)-C\geq b|z|-C$.
Then $w_\lambda(z)\geq b|z|-C$.
We also have
\[
(1-\lambda)u(x)+\lambda v\!\left(\frac{z-(1-\lambda)x}{\lambda}\right)
\ge b(1-\lambda)|x|-C.
\]
Since the left side function is continuous and tends to infinity
as $|x|\to\infty$, the minimum is attained, and equals $w_\lambda(z)$.
Computing the derivative of the left side with respect to $x$ at the minimizer $(x_*,y_*)$,
we get
\[(1-\lambda)\bigl(\nabla u(x_*)-\nabla v(y_*)\bigr)=0.\]
Hence $\nabla u(x_*)=\nabla v(y_*)$.

For a given $h\in\R^n$, let $(\widetilde x,\widetilde y)$ be any pair
satisfying
$(1-\lambda)\widetilde x+\lambda\widetilde y=z+h$.
Since the support plane of $u$ is $H_u(x)=u(x_*)+
\langle\nabla u(x_*), x-x_*\rangle$,
we have
\[u(\widetilde x)\ge u(x_*)+\langle\nabla u(x_*),\widetilde x-x_*\rangle.\]
A similar inequality holds for $v$.
These inequalities, together with
$\nabla u(x_*)=\nabla v(y_*)$, give
\[
(1-\lambda)u(\widetilde x)+\lambda v(\widetilde y)
\ge w_\lambda(z)+\langle\nabla u(x_*),h\rangle.
\]
Taking the infimum over all such pairs $(\widetilde x,\widetilde y)$, we obtain
$w_\lambda(z+h)\ge w_\lambda(z)+\langle\nabla u(x_*),h\rangle$.

To estimate the upper bound of $w_\lambda(z+h)$, it follows from
$(1-\lambda)x_*+\lambda y_*=z$ and the Hessian bounds of $u,v$ that
\begin{align*}
w_\lambda(z+h)&\le (1-\lambda)u(x_*+h)+\lambda v(y_*+h)\\
&\le w_\lambda(z)
+\langle\nabla u(x_*),h\rangle+\frac K2|h|^2.
\end{align*}
These bounds imply that
$0\le w_\lambda(z+h)-w_\lambda(z)-\langle\nabla u(x_*),h\rangle
\le\frac K2|h|^2.$
Dividing by $|h|$ and letting $h\to0$ shows that
$w_\lambda$ is differentiable at $z$ and
\[\nabla w_\lambda(z)=\nabla u(x_*)=\nabla v(y_*).\]
Since $w_\lambda$ is finite, convex, and differentiable
on $\R^n$, its gradient is continuous, i.e., $w_\lambda\in C^1(\R^n)$.

We now prove \eqref{eq3.1}.
Let $x,y\in\R^n$ satisfy $(1-\lambda)x+\lambda y=z$.
For $f,g\in\mathcal P_K$, their potentials are convex and have $K$-Lipschitz gradients.
The standard estimate in \cite[Corollary~1]{THG} gives
\begin{equation}\label{eq3.2}
u(x)-u(x_*)-\langle\nabla u(x_*),x-x_*\rangle
\ge\frac1{2K}|\nabla u(x)-\nabla u(x_*)|^2.
\end{equation}
Since $(1-\lambda)(x-x_*)+\lambda(y-y_*)=0$,
$\nabla u(x_*)=\nabla v(y_*)=\nabla w_\lambda(z)$,
and $w_\lambda(z)=(1-\lambda)u(x_*)+\lambda v(y_*)$,
it follows that
\begin{align*}
&(1-\lambda)u(x)+\lambda v(y)-w_\lambda(z)\\
&\ge\frac1{2K}
\bigl((1-\lambda)|\nabla u(x)-\nabla w_\lambda(z)|^2
+\lambda|\nabla v(y)-\nabla w_\lambda(z)|^2\bigr)\\
&=\frac{\lambda(1-\lambda)}{2K}
|\nabla u(x)-\nabla v(y)|^2
+\frac1{2K}
\bigl|(1-\lambda)\nabla u(x)+\lambda\nabla v(y)
-\nabla w_\lambda(z)\bigr|^2.
\end{align*}
\end{proof}

For the optimality proof in Section~\ref{sec:4}, we also need
an upper bound for the quantity in Lemma~\ref{lem:3.1}.

\begin{remark}\label{rem:3.2}
Under the assumptions of Lemma~\ref{lem:3.1}, assume also that
$\nabla^2u\succeq k{\rm Id}_n$ and $\nabla^2v\succeq k{\rm Id}_n$ for some $k>0$.
Then, for $x,y\in\R^n$ and $z=(1-\lambda)x+\lambda y$,
\[
(1-\lambda)u(x)+\lambda v(y)-w_\lambda(z)
\leq \frac{\lambda(1-\lambda)}{2k}|\nabla u(x)-\nabla v(y)|^2.
\]
\end{remark}

\begin{proof}
We consider the function
\begin{equation}\label{eq3.3}
\Psi_{x,y}(s)=(1-\lambda)u(x+\lambda s)
+\lambda v(y-(1-\lambda)s),\qquad s\in\R^n.
\end{equation}
The pairs $(\tilde x,\tilde y)=(x+\lambda s,y-(1-\lambda)s)$ cover
all possible pairs $(\tilde x,\tilde y)$ satisfying $z=(1-\lambda)\tilde x+\lambda\tilde y$,
since $s$ is arbitrary.
Thus $\min_s\Psi_{x,y}(s)=w_\lambda(z)$.
The lower Hessian bounds give
$\nabla^2\Psi_{x,y}(s)\succeq
k\lambda(1-\lambda){\rm Id}_n$, and hence
\[
\Psi_{x,y}(s)\ge
\Psi_{x,y}(0)+\langle\nabla\Psi_{x,y}(0),s\rangle
+\frac{k\lambda(1-\lambda)}2|s|^2.
\]
Taking the infimum over $s$, we obtain
\[
\begin{aligned}
w_\lambda(z)&\ge \min_s\left\{\Psi_{x,y}(0)+\frac{k\lambda(1-\lambda)}2\left|s+\frac{\nabla\Psi_{x,y}(0)}{k\lambda(1-\lambda)}\right|^2
-\frac{|\nabla\Psi_{x,y}(0)|^2}
{2k\lambda(1-\lambda)}
\right\}\\
&=\Psi_{x,y}(0)
-\frac{|\nabla\Psi_{x,y}(0)|^2}
{2k\lambda(1-\lambda)}.
\end{aligned}
\]
Since $\nabla\Psi_{x,y}(0)
=\lambda(1-\lambda)(\nabla u(x)-\nabla v(y))$ by \eqref{eq3.3},
and $\Psi_{x,y}(0)=(1-\lambda)u(x)+\lambda v(y)$,
we get
\begin{align*}
(1-\lambda)u(x)+\lambda v(y)-w_\lambda(z)
&\le\frac{\lambda^2(1-\lambda)^2}
{2k\lambda(1-\lambda)}
|\nabla u(x)-\nabla v(y)|^2\\
&=\frac{\lambda(1-\lambda)}{2k}
|\nabla u(x)-\nabla v(y)|^2.
\end{align*}
\end{proof}

For the next result, fix a coordinate order and let $T$ and
$S_\lambda$ be as in Lemma~\ref{lem:2.2}.
We define
\begin{equation}\label{eq3.4}
J_{\lambda,T}(x)=\sum_{i=1}^n
\log\!\left(
\frac{1-\lambda+\lambda\,\partial_iT_i(x)}
{(\partial_iT_i(x))^\lambda}
\right)\ge0.
\end{equation}
The above inequality follows from the weighted arithmetic-geometric mean inequality.
We also define
\begin{equation}\label{eq3.5}
L_{\lambda,T}(x)
=(1-\lambda)\nabla u(x)+\lambda\nabla v(T(x))
-\nabla w_\lambda(S_\lambda(x)).
\end{equation}

\begin{theorem}\label{thm:3.3}
Under the assumptions of Theorem~\ref{thm:1.1}, we have
\begin{equation}\label{eq3.6}
\begin{aligned}
\delta_\lambda(f,g)\ge{}&
\int_{\R^n}J_{\lambda,T}(x)f(x)\dd x
+\frac{\lambda(1-\lambda)}{2K}
\int_{\R^n}|\nabla u(x)-\nabla v(T(x))|^2f(x)\dd x\\
&+\frac1{2K}
\int_{\R^n}|L_{\lambda,T}(x)|^2f(x)\dd x.
\end{aligned}
\end{equation}
\end{theorem}

\begin{proof}
Let us consider
\begin{equation}\label{eq3.7}
B_\lambda(x)=(1-\lambda)u(x)+\lambda v(T(x))
-w_\lambda(S_\lambda(x))\ge0.
\end{equation}
Using \eqref{eq2.3} and the change of variables
$z=S_\lambda(x)$, we obtain
\begin{align*}
\int_{\R^n}e^{-w_\lambda(z)}\dd z
&=\int_{\R^n}e^{B_\lambda(x)}
f(x)^{1-\lambda}g(T(x))^\lambda
\det DS_\lambda(x)\dd x\\
&=\int_{\R^n}e^{B_\lambda(x)}f(x)
\frac{\det DS_\lambda(x)}{(\det DT(x))^\lambda}\dd x\\
&=\int_{\R^n}e^{J_{\lambda,T}(x)+B_\lambda(x)}
f(x)\dd x<\infty,
\end{align*}
where the finiteness follows from the remark below \eqref{eq1.2}.
Since $0\le J_{\lambda,T}+B_\lambda\leq e^{J_{\lambda,T}+B_\lambda}$,
it follows that $J_{\lambda,T}+B_\lambda$
is integrable with respect to the probability measure $f(x)dx$.
Jensen's inequality gives
\begin{equation}
\label{eq3.8}
\delta_\lambda(f,g)
=\log\int_{\R^n}e^{J_{\lambda,T}+B_\lambda}f\dd x
\ge\int_{\R^n}(J_{\lambda,T}+B_\lambda)f\dd x,
\end{equation}
which implies \eqref{eq3.6} by using the fact that
\[B_\lambda(x)\ge
\frac{\lambda(1-\lambda)}{2K}|\nabla u(x)-\nabla v(T(x))|^2+\frac1{2K}|L_{\lambda,T}(x)|^2,\]
by Lemma~\ref{lem:3.1}.
\end{proof}

\begin{proof}[Proof of Theorem \ref{thm:1.1}]
Let $B_\lambda$ be as in \eqref{eq3.7}.
Combining \eqref{eq3.8} with
Lemmas~\ref{lem:3.1} and~\ref{lem:2.2}, we obtain
\[
\begin{aligned}
\delta_\lambda(f,g)
&\ge\int_{\R^n}(J_{\lambda,T}+B_\lambda)f\dd x\\
&\ge\int_{\R^n}J_{\lambda,T}f\dd x
+\frac{\lambda(1-\lambda)}{2K}W_2^2(\mu_u,\mu_v)\\
&\ge\frac{\lambda(1-\lambda)}{2K}W_2^2(\mu_u,\mu_v).
\end{aligned}
\]
This proves \eqref{eq1.3}.

Suppose equality holds in \eqref{eq1.3}.
The proof gives that $\int_{\R^n}J_{\lambda,T}f\dd x=0$
and that equality holds in Jensen's inequality.
Strict convexity of the exponential then gives
$J_{\lambda,T}+B_\lambda=\delta_\lambda(f,g)$,
almost everywhere on $f\dd x$.
Since $J_{\lambda,T}$ and $B_\lambda$ are continuous and $f>0$,
we obtain
\[
J_{\lambda,T}\equiv0,\qquad
B_\lambda\equiv\delta_\lambda(f,g).
\]
Each nonnegative summand in \eqref{eq3.4} vanishes only when
$\partial_iT_i=1$.
Thus $\det DT=1$, and \eqref{eq2.3} gives $v\circ T=u$.

By Lemma~\ref{lem:2.1}, $u(x)\to\infty$ as $|x|\to\infty$,
so $u$ attains its minimum at some $x_0$.
Since $T$ is onto and $v\circ T=u$, we have
$\min v=\min u=u(x_0)$.
The definition of $w_\lambda$ and \eqref{eq3.7} therefore give
\[
u(x_0)\le w_\lambda(S_\lambda(x_0))
=(1-\lambda)u(x_0)+\lambda v(T(x_0))-B_\lambda(x_0)
=u(x_0)-\delta_\lambda(f,g).
\]
Thus $\delta_\lambda(f,g)\le0$.
Together with \eqref{eq1.3}, this yields
$\delta_\lambda(f,g)=0$ and $\mu_u=\mu_v$.
The uniqueness result for moment measures
\cite[Proposition~1 and Theorem~2]{CEK} then gives
$g(y)=f(y-c)$ for some $c\in\R^n$.

Conversely, suppose $g(y)=f(y-c)$, then $v(y)=u(y-c)$.
For $(1-\lambda)x+\lambda y=z$, the convexity of $u$ gives
\[
(1-\lambda)u(x)+\lambda v(y)
=(1-\lambda)u(x)+\lambda u(y-c)
\ge u(z-\lambda c).
\]
The pair $(x,y)=(z-\lambda c,z+(1-\lambda)c)$
satisfies $(1-\lambda)x+\lambda y=z$ and attains equality.
Hence $w_\lambda(z)=u(z-\lambda c)$, and then $\delta_\lambda(f,g)=0$.
Then the equality holds, since $\mu_u=\mu_v$
as moment measures are unchanged under translation.
\end{proof}

For a symmetric  positive definite matrix $H$ and probability measures
$\rho,\sigma$ on $\R^n$ with finite second moments, we write
\[
W_{2,H^{-1}}^2(\rho,\sigma)
=\inf_{\pi\in\Pi(\rho,\sigma)}
\int_{\R^n\times\R^n}
\langle H^{-1}(\xi-\zeta),\xi-\zeta\rangle
\dd\pi(\xi,\zeta).
\]
The next corollary extends \eqref{eq1.3} to the cases
of different matrix upper bounds for $\nabla^2u$ and $\nabla^2v$.

\begin{corollary}\label{cor:3.4}
Let $f=e^{-u}$ and $g=e^{-v}$ be probability densities on $\R^n$,
with $u,v\in C^2(\R^n)$ satisfying
$0\preceq\nabla^2u\preceq A_u$ and $0\preceq\nabla^2v\preceq A_v,$
where $A_u,A_v$ are positive definite matrices.
Let $T$ be as in Lemma~\ref{lem:2.2} and $H_\lambda=\lambda A_u+(1-\lambda)A_v$.
Then
\begin{equation}\label{eq3.9}
\delta_\lambda(f,g)\ge
\int_{\R^n}J_{\lambda,T}(x)f(x)\dd x
+\frac{\lambda(1-\lambda)}2
W_{2,H_\lambda^{-1}}^2(\mu_u,\mu_v).
\end{equation}
If $A_u=A_v=A$, the coefficient $\frac{\lambda(1-\lambda)}{2}$
is optimal for every
$\theta A\preceq\nabla^2u\preceq A,~\theta A\preceq\nabla^2v\preceq A$,
where $0\le\theta<1$.
\end{corollary}

\begin{proof}
Choose $K>0$ such that $A_u,A_v\preceq K{\rm Id}_n$.
Then $f,g\in\mathcal P_K$.
For the function in \eqref{eq3.3}, we have
\[
\begin{aligned}
\nabla^2\Psi_{x,y}(s)
&=\lambda(1-\lambda)
\bigl[\lambda\nabla^2u(x+\lambda s)
+(1-\lambda)\nabla^2v(y-(1-\lambda)s)\bigr] \preceq\lambda(1-\lambda)H_\lambda.
\end{aligned}
\]
Taylor's formula gives
\[
\begin{aligned}
\Psi_{x,y}(s)
&\le\Psi_{x,y}(0)
+\lambda(1-\lambda)
\langle\nabla u(x)-\nabla v(y),s\rangle+\frac{\lambda(1-\lambda)}2
\langle H_\lambda s,s\rangle.
\end{aligned}
\]
The right-hand side is minimized at
$s=-H_\lambda^{-1}(\nabla u(x)-\nabla v(y))$.
Since $\min_s\Psi_{x,y}(s)=w_\lambda((1-\lambda)x+\lambda y)$,
it follows that, for $y=T(x)$,
\[
B_\lambda(x)\ge\frac{\lambda(1-\lambda)}2
\bigl\langle
H_\lambda^{-1}(\nabla u(x)-\nabla v(T(x))),
\nabla u(x)-\nabla v(T(x))
\bigr\rangle.
\]
Thanks to \eqref{eq3.8} and Lemma~\ref{lem:2.2},
we can apply the definition of $W_{2,H_\lambda^{-1}}^2$ and obtain \eqref{eq3.9}.

When $A_u=A_v=A$, we can use the invertible change of variables
$y=A^{\frac{1}{2}}x$, which maps pairs satisfying
$\theta A\preceq\nabla^2u,\nabla^2v\preceq A$
onto pairs in $\mathcal P_{\theta,1}$.
The deficit is unchanged by computing the transform in $\delta_\lambda(f,g)$.
This maps $\mu_u,\mu_v$ into
$(A^{-\frac{1}{2}})_\#\mu_u$ and
$(A^{-\frac{1}{2}})_\#\mu_v$, which implies
\[
W_{2,A^{-1}}^2(\mu_u,\mu_v)
=W_2^2\bigl((A^{-\frac{1}{2}})_\#\mu_u,
(A^{-\frac{1}{2}})_\#\mu_v\bigr).
\]
Theorem~\ref{thm:1.2} therefore proves optimality without
the Jacobian term.
With the Jacobian term retained, the coefficient
$\frac{\lambda(1-\lambda)}{2}$
cannot be increased as $J_{\lambda,T}\ge0$.
\end{proof}

In particular, if $A_u=K_u{\rm Id}_n$ and
$A_v=K_v{\rm Id}_n$, then
$H_\lambda=[\lambda K_u+(1-\lambda)K_v]{\rm Id}_n$.
The definition of the weighted transport cost gives
$
W_{2,H_\lambda^{-1}}^2(\mu_u,\mu_v)
=\frac{W_2^2(\mu_u,\mu_v)}
{\lambda K_u+(1-\lambda)K_v}.
$
Thus the last term in \eqref{eq3.9} becomes
$\frac{\lambda(1-\lambda)}
{2[\lambda K_u+(1-\lambda)K_v]}W_2^2(\mu_u,\mu_v)$.

\section{Sharpness of the stability constant}\label{sec:4}

In this section, we first prove Theorem~\ref{thm:1.2} in dimension one
by perturbing a Gaussian density, and then obtain the high-dimensional case
by taking products with the same Gaussian density
in the remaining coordinates.
Let us prove the coupling of moment measures in Lemma \ref{lem:2.2}
is optimal in the one-dimensional case, which gives an integral formula for
$W_2^2(\mu_u,\mu_v)$ that we use in the perturbation calculation.

\begin{proposition}\label{prop:4.1}
Let $n=1$ and $f=e^{-u},g=e^{-v}\in\mathcal P_K$.
The increasing transport map $T$ in Lemma~\ref{lem:2.2}
satisfies
\begin{equation}\label{eq4.1}
W_2^2(\mu_u,\mu_v)
=\int_\R|u'(x)-v'(T(x))|^2f(x)\dd x.
\end{equation}
\end{proposition}

\begin{proof}
We define $F_f(x)=\int_{-\infty}^x f(t)\dd t$ and
$Q_f=F_f^{-1}$, and define $F_g,Q_g$ in the same way.
The inverses are well defined since $f,g>0$.
The increasing transport map $T$ satisfies $F_g(T(x))=F_f(x)$, and hence
$T(Q_f(s))=Q_g(s),$ $0<s<1.$

The map $Q_f$ transforms Lebesgue measure on $(0,1)$ to $f\dd x$,
and $Q_g$ transforms it to $g\dd y$.
Thus, by the definition of moment measures,
\[
\begin{aligned}
(u'\circ Q_f)_\#\dd s
&=(u')_\#(f\dd x)=\mu_u,\\
(v'\circ Q_g)_\#\dd s
&=(v')_\#(g\dd y)=\mu_v.
\end{aligned}
\]
Since $u,v$ are convex and $Q_f,Q_g$ are increasing,
we have that $u'\circ Q_f$ and $v'\circ Q_g$ are nondecreasing.
Therefore, they are a monotone coupling of $\mu_u,\mu_v$,
which is optimal for the quadratic cost on $\R$.
Computing its cost and changing variables
$s=F_f(x)$ with $\dd s=f(x)\dd x$, we obtain
$$ W_2^2(\mu_u,\mu_v)=\int_0^1|u'(Q_f(s))-v'(Q_g(s))|^2\dd s
=\int_\R|u'(x)-v'(T(x))|^2f(x)\dd x.$$
\end{proof}

The next lemma constructs perturbations of a Gaussian density
within $\mathcal P_{k,K}$ and gives the expansions needed
for the optimality proof.
\begin{lemma}\label{lem:4.2}
Let $0\le k<p<K$ and
$f_p(x)=\sqrt{\frac{p}{2\pi}}e^{-\frac{px^2}{2}}$ on $\R$.
Let us fix a nonzero $\tau\in C_c^\infty(\R)$.
For small $|\varepsilon|$, we define
$T_\varepsilon(x)=x+\varepsilon\tau(x),$
$g_\varepsilon\dd y=(T_\varepsilon)_\#(f_p\dd x),$
and $u_p=-\log f_p$ and $v_\varepsilon=-\log g_\varepsilon$.
Then $f_p,g_\varepsilon\in\mathcal P_{k,K}$.
For given $p,\tau,\lambda$, as $\varepsilon\to0$,
\begin{align}
W_2^2(\mu_{u_p},\mu_{v_\varepsilon})
&=\varepsilon^2\int_\R(\tau''-px\tau')^2f_p\dd x+O(|\varepsilon|^3),\label{eq4.2}\\
\delta_\lambda(f_p,g_\varepsilon)
&=\frac{\lambda(1-\lambda)}{2}\varepsilon^2
\int_\R\left[(\tau')^2+
\frac{1}{p}(\tau''-px\tau')^2\right]f_p\dd x
+O(|\varepsilon|^3).\label{eq4.3}
\end{align}
\end{lemma}

\begin{proof}
The conclusion $f_p\in\mathcal P_{k,K}$ is clearly true,
since $u_p''=p$ by assumptions.
We now verify that $g_\varepsilon\in\mathcal P_{k,K}$.
For $|\varepsilon|\|\tau'\|_\infty<\frac{1}{2}$, we have
$T_\varepsilon'=1+\varepsilon\tau'>\frac{1}{2}$.
Since $T_\varepsilon$ is the identity outside a compact interval,
it is an increasing smooth diffeomorphism of $\R$.
The change-of-variables formula gives
$g_\varepsilon(T_\varepsilon(x))T_\varepsilon'(x)=f_p(x)$ for every $x$.
Taking logarithms, we obtain, for every $x$,
\[
v_\varepsilon(T_\varepsilon(x))
=u_p(x)+\log(1+\varepsilon\tau'(x)).
\]
By the definition, we have $u_p'(x)=px$, which implies, for every $x$,
\[
v_\varepsilon'(T_\varepsilon(x))
=\frac{px}{1+\varepsilon\tau'(x)}
+\frac{\varepsilon\tau''(x)}
{(1+\varepsilon\tau'(x))^2}.
\]
Applying the chain rule once more and expanding in $\varepsilon$,
we obtain
\begin{equation}\label{eq4.4}
\begin{aligned}
v_\varepsilon''(T_\varepsilon(x))
&=\frac{1}{1+\varepsilon\tau'(x)}
\frac{\mathrm d}{\mathrm dx}
\left(
\frac{px}{1+\varepsilon\tau'(x)}
+\frac{\varepsilon\tau''(x)}
{(1+\varepsilon\tau'(x))^2}
\right)\\
&=p+\varepsilon
\bigl(\tau'''(x)-px\tau''(x)-2p\tau'(x)\bigr)
+O(\varepsilon^2).
\end{aligned}
\end{equation}
The first-order remainder is uniform in $x$.
Indeed, since all derivatives of $\tau$ vanish outside a fixed compact interval,
and $1+\varepsilon\tau'>\frac{1}{2}$ and $T_\varepsilon$ is onto,
it follows that $\|v_\varepsilon''-p\|_\infty\le C_{p,\tau}|\varepsilon|$.
Choose $|\varepsilon|$ so that
$C_{p,\tau}|\varepsilon|<\min\{p-k,K-p\}$,
and $k\le v_\varepsilon''\le K$.
By $g_\varepsilon\dd y=(T_\varepsilon)_\#(f_p\dd x),$ we have
$\int_\R g_\varepsilon (y)\dd y=\int_\R f_p(x)\dd x=1$.
This proves $g_\varepsilon\in\mathcal P_{k,K}$.

We next use Proposition~\ref{prop:4.1} to compute the Wasserstein distance.
Expanding the formula for $v_\varepsilon'$ gives
\[
px-v_\varepsilon'(T_\varepsilon(x))
=-\varepsilon\bigl(\tau''(x)-px\tau'(x)\bigr)
+O(\varepsilon^2).
\]
The first-order remainder is uniform and supported in a fixed compact interval.
This, together with $u_p'(x)=px$, immediately implies \eqref{eq4.2}.

For the deficit, we need to compute the Jacobian term in \eqref{eq3.8}.
By the definition of $J_{\lambda,T_\varepsilon}$ and $T_\varepsilon'=1+\varepsilon\tau'$,
it holds
\begin{align}\nonumber
J_{\lambda,T_\varepsilon}(x)
&=\log(1+\lambda\varepsilon\tau'(x))
-\lambda\log(1+\varepsilon\tau'(x))\\
&=\frac{\lambda(1-\lambda)}{2}\varepsilon^2
(\tau'(x))^2+O(|\varepsilon|^3).\label{eq4.5}
\end{align}

We next estimate $B_{\lambda,\varepsilon}$ in \eqref{eq3.7}.
By $\|v_\varepsilon''-p\|_\infty\le C_{p,\tau}|\varepsilon|$,
the Hessian is bounded by
$p+C_{p,\tau}|\varepsilon|$ from above and
$p-C_{p,\tau}|\varepsilon|$ from below.
Lemma~\ref{lem:3.1} and Remark~\ref{rem:3.2} show that
\[
\begin{aligned}
B_{\lambda,\varepsilon}(x)
&\ge\frac{\lambda(1-\lambda)}
{2(p+C_{p,\tau}|\varepsilon|)}
|px-v_\varepsilon'(T_\varepsilon(x))|^2,\\
B_{\lambda,\varepsilon}(x)
&\le\frac{\lambda(1-\lambda)}
{2(p-C_{p,\tau}|\varepsilon|)}
|px-v_\varepsilon'(T_\varepsilon(x))|^2.
\end{aligned}
\]
The above coefficients are $\frac{\lambda(1-\lambda)}{2p}+O(|\varepsilon|)$.
Combining these bounds with the previous gradient expansion,
we obtain
\begin{equation}\label{eq4.6}
B_{\lambda,\varepsilon}(x)
=\frac{\lambda(1-\lambda)}{2p}\varepsilon^2
\bigl(\tau''(x)-px\tau'(x)\bigr)^2
+O(|\varepsilon|^3),
\end{equation}
which is uniformly in $x$.
Outside the support set of $\tau $, we have
$T_\varepsilon=\id$ and $g_\varepsilon=f_p$.
Hence, $J_{\lambda,T_\varepsilon}=0$ and $B_{\lambda,\varepsilon}=0$.
Therefore, the estimates \eqref{eq4.5} and \eqref{eq4.6} show that
$J_{\lambda,T_\varepsilon}+B_{\lambda,\varepsilon}
=O(\varepsilon^2)$ uniformly, with support in the interval.

By applying \eqref{eq3.8}, the above estimates show
\[
\begin{aligned}
\delta_\lambda(f_p,g_\varepsilon)
&=\log\int_\R
e^{J_{\lambda,T_\varepsilon}+B_{\lambda,\varepsilon}}
f_p\dd x\\
&=\log\left(
1+\int_\R
(J_{\lambda,T_\varepsilon}+B_{\lambda,\varepsilon})
f_p\dd x+O(\varepsilon^4)
\right)\\
&=\int_\R
(J_{\lambda,T_\varepsilon}+B_{\lambda,\varepsilon})
f_p\dd x+O(\varepsilon^4).
\end{aligned}
\]
This, together with \eqref{eq4.5} and \eqref{eq4.6}, implies the result of \eqref{eq4.3}.
\end{proof}

\begin{proof}[Proof of Theorem~\ref{thm:1.2}]
By Theorem~\ref{thm:1.1}, we have
\begin{equation*}
\inf_{\substack{f=e^{-u},\,g=e^{-v}\in\mathcal P_{k,K}\\W_2(\mu_u,\mu_v)>0}}
\frac{\delta_\lambda(f,g)}{W_2^2(\mu_u,\mu_v)}
\geq \frac{\lambda(1-\lambda)}{2K}.
\end{equation*}
For the reverse inequality, we first take $n=1$ and fix $k<p<K$.
Let us consider
\[
\tau_j(x)=\frac{\phi(x)\sin(jx)}{j^2},
\qquad j\ge1,
\]
for a given nonzero $\phi\in C_c^\infty(\R)$.
Then
\begin{align*}
\tau_j'(x)&=\frac{\phi(x)\cos(jx)}{j}+\frac{\phi'(x)\sin(jx)}{j^2},\\
\tau_j''(x)-px\tau_j'(x)&=-\phi(x)\sin(jx)+O(j^{-1}).
\end{align*}
Therefore, for $f_p(x)=\sqrt{\frac{p}{2\pi}}e^{-\frac{px^2}{2}}$ on $\R$,
we have $\int_\R(\tau_j')^2f_p\dd x\to0$, while
$\int_\R(\tau_j''-px\tau_j')^2f_p\dd x$
has a positive limit.
In fact,
\begin{align}
\int_\R(\tau_j')^2f_p\dd x
&=\int_\R
\left(\frac{\phi\cos(jx)}{j}
+\frac{\phi'\sin(jx)}{j^2}\right)^2 f_p\dd x
=O(j^{-2}),\label{eq4.7}
\end{align}
and
\begin{align}
\int_\R(\tau_j''-px\tau_j')^2f_p\dd x
&=\int_\R\phi^2\sin^2(jx)f_p\dd x+O(j^{-1})\notag\\
&=\frac{1}{2}\int_\R\phi^2(1-\cos(2jx))f_p\dd x+O(j^{-1})\notag\\
&=\frac{1}{2}\int_\R\phi^2f_p\dd x
+\frac{1}{4j}\int_\R(\phi^2f_p)'\sin(2jx)\dd x
+O(j^{-1})\notag\\
&\xrightarrow{j\to\infty}
\frac{1}{2}\int_\R\phi^2f_p\dd x>0.\label{eq4.8}
\end{align}

Let $g_{\varepsilon,j}=e^{-v_{\varepsilon,j}}$ be the
density given by Lemma~\ref{lem:4.2} with $\tau=\tau_j$.
For sufficiently small $|\varepsilon|$, both densities belong to
$\mathcal P_{k,K}$. The integral on the left of \eqref{eq4.8}
is the coefficient of $\varepsilon^2$ in \eqref{eq4.2}, so
$W_2(\mu_{u_p},\mu_{v_{\varepsilon,j}})>0$ for sufficiently small
$\varepsilon>0$. Dividing \eqref{eq4.3} by \eqref{eq4.2}
and letting $\varepsilon\to0$, we obtain
\[
\lim_{\varepsilon\to0}
\frac{\delta_\lambda(f_p,g_{\varepsilon,j})}
{W_2^2(\mu_{u_p},\mu_{v_{\varepsilon,j}})}
=\frac{\lambda(1-\lambda)}{2p}
\left(
1+\frac{p\int_\R(\tau_j')^2f_p\dd x}
{\int_\R(\tau_j''-px\tau_j')^2f_p\dd x}
\right).
\]
By \eqref{eq4.7} and \eqref{eq4.8}, the fraction in the bracket
tends to zero as $j\to\infty$. Hence the infimum in \eqref{eq1.4}
is at most $\frac{\lambda(1-\lambda)}{2p}$.
Then the one-dimensional case in \eqref{eq1.4} follows by letting $p\rightarrow K$.

For $n>1$, we set
\[
f(x)=\prod_{i=1}^n f_p(x_i),\qquad
g(x)=g_{\varepsilon,j}(x_1)
\prod_{i=2}^n f_p(x_i).
\]
Letting $u=-\log f$ and
$v=-\log g$, we have
\[
\nabla^2u=p{\rm Id}_n,\qquad
\nabla^2v
=\operatorname{diag}
\bigl(v_{\varepsilon,j}''(x_1),p,\ldots,p\bigr),
\]
and $f,g\in\mathcal P_{k,K}$ for small $\varepsilon>0$.
For the pair $f_p,g_{\varepsilon,j}$, we define
\[
w_\lambda(z_1)
=\inf_{(1-\lambda)x_1+\lambda y_1=z_1}
\bigl\{(1-\lambda)u_p(x_1)+\lambda v_{\varepsilon,j}(y_1)\bigr\}.
\]
For each $i\ge2$, it follows from the coordinate constraints
$(1-\lambda)x_i+\lambda y_i=z_i$
and the convexity of $u_p$ that
$(1-\lambda)u_p(x_i)+\lambda u_p(y_i)\ge u_p(z_i)$,
with equality at $x_i=y_i=z_i$.
Since the coordinate constraints are independent, we have
\[
\begin{aligned}
w_\lambda(z)
&=\inf_{(1-\lambda)x_1+\lambda y_1=z_1}
\left\{(1-\lambda)u_p(x_1)+\lambda v_{\varepsilon,j}(y_1)
+\sum_{i=2}^n u_p(z_i)\right\}\\
&=w_\lambda(z_1)+\sum_{i=2}^n u_p(z_i).
\end{aligned}
\]
Thus $e^{-w_\lambda(z)}
=e^{-w_\lambda(z_1)}\prod_{i=2}^n f_p(z_i)$.
Integrating in $z_2,\ldots,z_n$ gives a factor of $1$ in each
coordinate. Taking logarithms yields
$\delta_\lambda(f,g)
=\delta_\lambda(f_p,g_{\varepsilon,j}).$

Since the gradients act separately on the coordinates,
\[
\mu_{u}=\mu_{u_p}^{\otimes n},\qquad
\mu_{v}=\mu_{v_{\varepsilon,j}}
\otimes\mu_{u_p}^{\otimes(n-1)},
\]
where $\otimes$ denotes the product of measures, and
$\mu^{\otimes m}$ denotes the product of $m$ copies of $\mu$.
The squared Wasserstein distance between the first-coordinate marginals is $W_2^2(\mu_{u_p},\mu_{v_{\varepsilon,j}})$.
Since the remaining coordinates are equal,
then we get
\[
W_2^2(\mu_{u},\mu_{v})
=W_2^2(\mu_{u_p},\mu_{v_{\varepsilon,j}}).
\]
The ratio is therefore the same as in dimension one, which
proves \eqref{eq1.4} in every dimension.
\end{proof}

We use the same perturbations to study the additional terms in
Theorem~\ref{thm:3.3}.

\begin{remark}\label{rem:4.3}
Let $n\ge1$, $0\le k<K$ and $0<\lambda<1$. The coefficient of $W_2^2$ in \eqref{eq1.3} remains
optimal when both additional terms in \eqref{eq3.6} are included
on the right-hand side. More precisely,
\begin{equation}\label{eq4.9}
\inf_{\substack{f,g\in\mathcal P_{k,K}\\
W_2(\mu_u,\mu_v)>0}}
\frac{\displaystyle
\delta_\lambda(f,g)
-\int_{\R^n}\left(
J_{\lambda,T}+\frac{|L_{\lambda,T}|^2}{2K}
\right)f\dd x}
{W_2^2(\mu_u,\mu_v)}
=\frac{\lambda(1-\lambda)}{2K}.
\end{equation}
\end{remark}

\begin{proof}
Using Theorem~\ref{thm:3.3}, Lemma~\ref{lem:2.2}, and the
nonnegativity of the additional terms, we obtain
\[
\begin{aligned}
\frac{\lambda(1-\lambda)}{2K}W_2^2(\mu_u,\mu_v)
&\le \delta_\lambda(f,g)
-\int_{\R^n}\left(
J_{\lambda,T}+\frac{|L_{\lambda,T}|^2}{2K}
\right)f\dd x\\
&\le \delta_\lambda(f,g).
\end{aligned}
\]
The first inequality gives the lower bound of
the left side in \eqref{eq4.9} by $\frac{\lambda(1-\lambda)}{2K}$.
The second inequality and \eqref{eq1.4} imply its upper bound.
\end{proof}

\medbreak

{\bf Acknowledgements.}
This work was supported by
the Natural Science Basic Research Program of Shaanxi Province of China (2026JC-YBMS-0065).

\bigbreak

\begin{samepage}
\noindent Denghui Wu\\
College of Science, Northwest A\&F University,
Yangling, Shaanxi 712100, China\\
E-mail: {\tt wudenghui66@nwafu.edu.cn, wudenghui66@163.com}
\medskip

\noindent Zhiyuan Du\\
College of Science, Northwest A\&F University,
Yangling, Shaanxi 712100, China\\
E-mail: {\tt duzhiyuan1219@163.com}
\medskip

\noindent Xiangjun Zhao\\
College of Science, Northwest A\&F University,
Yangling, Shaanxi 712100, China\\
E-mail: {\tt zhaoxiangjun14@163.com}
\end{samepage}

\end{document}